\documentclass[11pt]{article}
\usepackage[T1]{fontenc}
\usepackage{amsmath,amssymb,amsthm,mathtools,geometry,fancyhdr,booktabs,array}
\usepackage{mathrsfs}
\usepackage{hyperref}
\normalfont\upshape

\hypersetup{hidelinks,pdftitle={The invariant center of the principal block in type A},
 pdfauthor={Nicolas Hemelsoet, Anna Lachowska, You Qi}}

\theoremstyle{definition}
\newtheorem{thm}{Theorem}[section]
\newtheorem{prop}[thm]{Proposition}
\newtheorem{lem}[thm]{Lemma}
\newtheorem{cor}[thm]{Corollary}
\newtheorem{rem}[thm]{Remark}
\newtheorem{ex}[thm]{Example}
\numberwithin{equation}{section}

\newcommand{\C}{\mathbb C}
\newcommand{\ul}{\mathsf{u}}
\newcommand{\zl}{\mathsf{z}}
\newcommand{\g}{\mathfrak g}
\newcommand{\h}{\mathfrak h}
\newcommand{\fb}{\mathfrak b}
\newcommand{\fn}{\mathfrak n}
\newcommand{\s}{\mathfrak{sl}}
\newcommand{\SL}{\mathrm{SL}}
\newcommand{\W}{\mathfrak S}
\newcommand{\DC}{\mathsf{DC}}
\newcommand{\DF}{\mathsf{DF}}
\newcommand{\HH}{\mathrm{HH}}
\newcommand{\mH}{\mathrm H}
\newcommand{\Ntilde}{\widetilde{\mathcal N}}
\newcommand{\Sym}{\operatorname{Sym}}
\newcommand{\Tr}{\operatorname{tr}}

\newcommand{\End}{\operatorname{End}}
\newcommand{\RHom}{\mathrm R\!\operatorname{Hom}}
\newcommand{\RG}{\mathrm R\Gamma}
\newcommand{\Perf}{\operatorname{Perf}}
\newcommand{\cB}{\mathcal{B}}
\newcommand{\Spec}{\operatorname{Spec}}
\newcommand{\Map}{\operatorname{Map}}
\newcommand{\Ann}{\operatorname{Ann}}
\newcommand{\otL}{\mathbin{\otimes^{\mathrm L}}}
\newcommand{\Xiso}{\mathcal{X}}
\newcommand{\Xn}{\Xiso^{\mathrm{norm}}}
\newcommand{\Com}{\mathcal C}
\newcommand{\cF}{\mathcal{F}}
\newcommand{\bG}{\mathbb{G}_m}
\newcommand{\OO}{\mathcal O}
\newcommand{\TT}{\mathbf T}
\newcommand{\Lo}{\mathcal L}
\newcommand{\DHarm}{\mathsf{DH}}
\newcommand{\re}{\mathrm{red}}
\newcommand{\ux}{\mathbf{x}}
\newcommand{\uy}{\mathbf{y}}
\newcommand{\ut}{\mathbf{t}}
\newcommand{\uc}{\mathbf{c}}

\title{On the principal block center of 
  \texorpdfstring{$\ul_q(\s_m)$}{the small quantum group in type A} and diagonal coinvariants}
\author{Nicolas Hemelsoet, Anna Lachowska and You Qi}
\date{December 14, 2026}

\begin{document}
\maketitle\thispagestyle{empty}

\begingroup
\renewcommand{\thefootnote}{}\makeatletter\renewcommand{\@makefntext}[1]{\noindent#1}\makeatother
\endgroup

\begin{abstract}
We identify the invariant center of the principal block of the small quantum group in type A, as a bigraded algebra, with the commutative algebra of differential operators that act on the Vandermonde in Haiman's operator theorem. Evaluation on the Vandermonde transports this product to an explicit product on the diagonal harmonics, the dual of Haiman's diagonal coinvariant ring. 
Its dimension is $(m+1)^{m-1}$. Contraction with tautological Chern classes maps the invariant center onto the operator algebra, and a duality with functions on the double loop space of the flag variety gives the reverse bound. For the whole principal block, the same duality identifies triviality of the $\SL_m$-action with normality of the reduced isospectral commuting variety.
\end{abstract}

\section*{Introduction}
\addcontentsline{toc}{section}{Introduction}
Let $\ul_q(\g)$ be the small quantum group of a simple Lie algebra $\g$ at a root of unity $q$, and let $\zl_0(\g)$ be the center of its principal block. Bezrukavnikov and the second author \cite{BL}, building on the derived Springer description of the principal block by Arkhipov, Bezrukavnikov and Ginzburg \cite{ABG}, identified $\zl_0(\g)$ with a part of the Hochschild cohomology of the Springer resolution $\Ntilde=T^*(G/B)$:
\[
 \zl_0(\g)\cong\bigoplus_{i+j+k=0}\mH^i(\Ntilde,\wedge^jT_{\Ntilde})_k ,
\]
where $k$ is the weight for the $\bG$-action along the cotangent fibers. Let $G$ be the connected algebraic group with Lie algebra $\g$ acting on $\Ntilde$; its action factors through the adjoint group. This description is equivariant for $G$, and it equips $\zl_0(\g)$ with a bigrading and with an action of $\mathfrak{sl}_2$ of Lefschetz type \cite{LQone}.

\paragraph{The conjecture.}
When $\g$ is clear from the context, we will abbreviate $\zl_0(\g)$ by just $\zl_0$. Throughout this paper, we fix $G=\SL_m(\C)$, which acts on $\zl_0=\zl_0(\s_m)$. 

For $\g=\s_m$ the second and third authors used this description to compute $\zl_0$ for $m=3$ and $m=4$ \cite{LQone}. The answers have dimensions $16$ and $125$ (see \cite{Atlas} for these and other computed centers), and their bigraded dimensions are those of Haiman's diagonal coinvariant algebra
\[
 \DC_m=\C[\ux,\uy]\big/\big(\C[\ux,\uy]^{\W_m}_+\big) ,
 \qquad \dim\DC_m=(m+1)^{m-1},
\]
after a change of bigrading. This led to the conjecture \cite[Conj.~4.9]{LQone} that for every $m$ there is an isomorphism of bigraded vector spaces
\begin{equation}\label{eq:conj}
 \zl_0(\s_m)\cong\DC_m .
\end{equation}
In its full form the conjecture also asks for an action of $\W_m$ on $\zl_0$ under which \eqref{eq:conj} is equivariant up to the sign character, compatibly with the two $\mathfrak{sl}_2$-actions.

The conjectural isomorphism \eqref{eq:conj} then separates into two statements of a different nature:
\begin{enumerate}
\item[(1)] the action of $G$ on $\zl_0$ is trivial, that is, $\zl_0=\zl_0^G$;
\item[(2)] the invariant part $\zl_0^G(\s_m)$ is isomorphic to $\DC_m$ as a bigraded vector space.
\end{enumerate}
This paper proves (2) for all $m$, in the stronger form of an isomorphism of algebras $\zl_0^G\cong(\DC_m^\vee,\star)$ for an explicit product $\star$ on the dual space. We also reformulate (1) as a normality statement in the geometry of commuting matrices, providing evidence for the cases where $2\leq m \leq 8$.

\paragraph{Earlier work on the invariant part.}
One half of (2), the inequality $\dim\zl_0^G\ge(m+1)^{m-1}$, was established through the constructible side of the theory. Bezrukavnikov, Boixeda Alvarez, Shan and Vasserot \cite{BBASV}, building on the work of Boixeda Alvarez and Losev \cite{BAL}, constructed an injective algebra homomorphism from the cohomology of a homogeneous affine Springer fiber into the $G$-invariant part of the center of the small quantum group, and conjectured that it is an isomorphism. On the regular block in type A the source has dimension $(m+1)^{m-1}$ \cite{BBASV}. The dimension of this geometric subalgebra was computed independently by Kivinen and the first two authors \cite{HKL}, who also related its conjectural bigrading to that of the diagonal coinvariants. These results realize a space of the size of $\DC_m$ inside $\zl_0^G$. They do not bound $\zl_0^G$ from above.

\paragraph{Main results.}
Our first contribution is a new proof of the lower bound that stays entirely within the coherent picture of \cite{ABG,BL}. Contraction with the tautological Chern classes of $G/B$ defines a ring homomorphism from $\zl_0^G$, the Taylor map of Section~\ref{sec:taylor}. We construct explicit invariant classes $\xi_1=\tau,\xi_2,\ldots,\xi_{m-1}$ extending the Poisson bivector $\tau$, and show using Haiman's operator theorem \cite{Haiman} that the Taylor map sends $\zl_0^G$ onto the algebra $\mathsf A_m$ of differential operators generated by $\partial_{x_i}$ and $E_r=\sum_iy_i\partial_{x_i}^r$ acting on the Vandermonde determinant $\Delta=\prod_{1\le i<j\le m}(x_i-x_j)\in\C[x_1,\ldots,x_m]$, where $y_i$ acts by multiplication (Proposition~\ref{prop:surjection}). The algebra $\mathsf A_m$ has dimension $(m+1)^{m-1}$.

The authors of \cite{BBASV}, studying the cohomology of the affine Springer fibers, knew of a subalgebra in $\zl_0$ isomorphic to $\mathsf A_m$; in particular, this was discussed in conversations with Pablo Boixeda Alvarez. Thus, the construction we present is the coherent side of the story. 

Our second contribution is the reverse inequality. Koszul duality and Serre duality on the odd tangent bundle of $G/B$ identify $\zl_0$ with the linear dual of the space of functions on a derived double loop space of $G/B$. By a theorem of Ginzburg \cite{Gin} these functions form the coordinate ring $\DF_m$ of the fiber over the zero matrix pair of the normalized isospectral commuting variety (Theorem~\ref{thm:dual}). The invariants $\DF_m^G$ are a quotient of $\DC_m$ (Corollary~\ref{cor:fiber}), so $\dim\zl_0^G\le(m+1)^{m-1}$. Together the two bounds give the main theorem.

\medskip\noindent\textbf{Theorem~\ref{thm:main}.} \emph{The Taylor map is an isomorphism of bigraded algebras $\zl_0^G\cong\mathsf A_m$. Composing with evaluation at the Vandermonde gives an isomorphism of algebras
\[
 \zl_0^G\cong(\DC_m^\vee,\star),\qquad (\psi_1\Delta)\star(\psi_2\Delta)=(\psi_1\psi_2)\Delta,\qquad 1_\star=\Delta,
\]
where $\DC_m^\vee$ is realized as the diagonal harmonics and $\psi_1,\psi_2$ range over the operator algebra. This isomorphism reflects the first degree, and $\dim\zl_0^G=(m+1)^{m-1}$.}

\medskip
Every diagonal harmonic is of the form $\psi\Delta$ by Haiman's operator theorem, and $\star$ is well-defined because the operator algebra is commutative. The product is supplied by the Taylor map; the duality of Theorem~\ref{thm:dual} provides only the underlying $G$-module (Remark~\ref{rem:star}). For $m\ge3$ the algebra $(\DC_m^\vee,\star)$ is not isomorphic to the diagonal coinvariant ring $\DC_m$ (Remark~\ref{rem:star}). The symmetric group action and the sign twist of the original conjecture are realized on $\zl_0^G$ by Corollary~\ref{cor:weyl}. Since the homomorphism of \cite{BBASV} is injective and its source has the same dimension, our upper bound shows that it is an isomorphism onto the invariant part of the principal block in type A whenever the assumptions on $q$ of both results are satisfied.

\paragraph{What remains.}
The conjecture \eqref{eq:conj} is thereby reduced to statement (1). It is known for $m\le4$ by \cite{LQone,LQderived}, for $m=5$ by \cite{HV}, and for $6\le m\le8$ by the computer-assisted certificates of the database \cite{Atlas}, and it is open for $m\ge9$. The duality of Theorem~\ref{thm:dual} translates it into geometry: the action of $G$ on $\zl_0$ is trivial if and only if the reduced isospectral commuting variety of $\s_m$ is normal (Corollary~\ref{cor:normal}). Normality of this variety was expected by Haiman \cite[\S7.2.1]{Survey}, and Ginzburg's theorem \cite{Gin} concerns its normalization. Statement (1) is special to type A: for $\g=\mathfrak{so}_5$ the principal block center contains a five-dimensional representation of $G$ \cite[Appendix~A.2]{LQtwo}. Singular blocks are not treated here.

\paragraph{Organization.}
Section~\ref{sec:main} fixes conventions, defines the product $\star$ on the diagonal harmonics, and states the main theorem. Section~\ref{sec:taylor} constructs the Taylor map and proves that its image is $\mathsf A_m$. Section~\ref{sec:fiber} relates functions on the isospectral fiber to the diagonal coinvariants, and Section~\ref{sec:duality} proves the duality between the center and these functions; it begins with an outline and a review of loop spaces and the torus. Section~\ref{sec:normal} completes the proof of the main theorem and gives the normality criterion. Section~\ref{sec:examples} records presentations of $\mathsf A_m$ for $m=3,4$ and discusses other types.

\paragraph{Acknowledgements.}
We are grateful to Pablo Boixeda Alvarez for generously sharing his ideas and insights during his visits to École Polytechnique Fédérale de Lausanne and the University of Virginia, and we thank both institutions for their hospitality and support.

The key connection to the isospectral commuting varieties in \cite{Gin}, which enabled us to establish the upper bound on the dimension of the invariant part of the principal-block center, was identified using Claude. In addition, the authors used ChatGPT (Astra 6.2) and Claude (Fable 5.2) for structural organization, language editing, and manuscript auditing.

Y.~Q. is partially supported by the Simons Foundation and the National Science Foundation (DMS-2401376). A.~L. is grateful for the support from Faculté des Sciences de Base at
École
Polytechnique Fédérale de Lausanne.

\section{The invariant center}\label{sec:main}
We start by recalling some notation and introducing the two versions of the center we want to compare: the (coherent) geometric and the combinatorial descriptions. Throughout, we reserve $\cong$ for isomorphisms of modules or sheaves, including identifications in derived categories, and $\simeq$ for homotopy or derived equivalences of spaces or stacks.

Let $G=\SL_m(\C)$ with $m\ge2$, let $B$ be its upper triangular Borel subgroup, put $\cB=G/B$, and write $N=\dim\cB=\binom m2$.
Fix a primitive root $q$ of odd order $\ell>m$ relatively prime to $m$. Let $\mathsf u_0$ be the principal block of $\ul_q(\s_m)$ in the odd-order convention of \cite[\S1.2]{BL}, and let $\zl_0=\zl(\mathsf u_0)$ be its center. The Lie algebras of $G$, $B$ and the diagonal torus $T_0$ will be denoted $\g$, $\fb$ and $\h$ respectively.

Let $\Ntilde=T^*\cB$ be the Springer resolution of the nilpotent cone $\mathcal{N}$, with projection $\pi:\Ntilde\to\cB$. The weight grading on functions and polyvector fields on $\Ntilde$ is the one given by the $\bG$-action generated by the Euler vector field of the cotangent fibers, normalized so that the weight of a homogeneous section is twice its eigenvalue under the Euler vector field action. Thus, a fiber-linear function has weight $2$ and a vertical vector field has weight $-2$. The derived Springer description of the principal block \cite{ABG,BL} and the multiplicative HKR isomorphism \cite{CVdB,Hem} give
\begin{equation}\label{eq:hkr}
 \zl_0\cong\bigoplus_{i,j\ge0}\mH^i(\Ntilde,\wedge^j T_{\Ntilde})_{-i-j},
 \qquad (a,b)=\left(\frac{i+j}{2},\frac{j-i}{2}\right).
\end{equation}
All weights are even, since fiber coordinates have weight $2$ and vertical vectors have weight $-2$. Hence $i+j$ is even on every nonzero summand and $a,b$ are integers. On the right-hand side, the multiplication is the usual cohomology cup product followed by exterior multiplication of polyvector fields. In the cohomological direction, the HKR map is followed by contraction with $\operatorname{Td}(\Ntilde)^{-1/2}$ \cite[Thm.~1.5, Cor.~1.6]{Hem}. The Todd class is intrinsic to the tangent bundle and is $G$-invariant. The bigrading used below is the one transported from this ring. The action of $G$ on $\Ntilde$ gives the action in \eqref{eq:hkr}. On the principal-block center, the induced $\g$-action agrees with the quantum Frobenius divided-power action \cite[Cor.~3.8, Thm.~3.11, Rem.~3.12]{LQderived}.

On the combinatorial side, let $\C[\ux,\uy]:=\C[x_1,\ldots,x_m,y_1,\ldots,y_m]$ be the polynomial ring in two sets of $m$ variables. Put
\[
 \Delta=\prod_{i<j}(x_i-x_j),\qquad \partial_{x_i}=\partial/\partial x_i,
 \qquad E_r=\sum_i y_i \partial_{x_i}^r .
\]
Let $\mathscr A$ be the commutative algebra of operators generated by the $\partial_{x_i}$ and $E_r$ for $1\le r<m$. Set $\mathsf A_m=\mathscr A/\Ann_{\mathscr A}(\Delta)$, with degrees $(1,0)$ and $(r,1)$ on these generators. Write $\DC_m=\C[\ux,\uy]/(\C[\ux,\uy]^{\W_m}_+)$ for the usual diagonal coinvariant ring, bigraded by $\ux$-degree and $\uy$-degree. Since $\sum_ix_i$ and $\sum_iy_i$ lie in the ideal and $\C[\ux,\uy]^{\W_m}\to\C[\h^2]^{\W_m}$ is onto, we have the isomorphism
\begin{equation}\label{eq:DC-h-h-quotient}
 \DC_m\cong\C[\h^2]/\left(\C[\h^2]^{\W_m}_+\right),
\end{equation}
where $\h$ is the trace-zero Cartan subalgebra.

Let $\DHarm_m\subset\C[\ux,\uy]$ be the space of diagonal harmonics, the common kernel of the operators $u(\partial_{\ux},\partial_{\uy})$ for all $u\in\C[\ux,\uy]^{\W_m}_+$. The \emph{apolar pairing}
\begin{equation}
  \label{eq:apolar}
  \langle\mbox{-},\mbox{-}\rangle:\DC_m\otimes\DHarm_m \to \C, \qquad   \langle f,g\rangle=\bigl(f(\partial_{\ux},\partial_{\uy})g\bigr)(0)
\end{equation}
identifies $\DHarm_m$ with $\DC_m^\vee$ as bigraded vector spaces. By Lemma~\ref{lem:eval} below, the evaluation map
\[
\mathsf A_m\to\DHarm_m, \qquad \psi\mapsto \psi\Delta,
\]
is a linear isomorphism, sending bidegree $(a,b)$ to bidegree $(N-a,b)$. For $g_1,g_2\in\DHarm_m$ write $g_1=\psi_1\Delta$ and $g_2=\psi_2\Delta$ with $\psi_1,\psi_2\in\mathscr A$, and put
\begin{equation}\label{eq:star}
 g_1\star g_2=(\psi_1\psi_2)\Delta=\psi_1g_2 .
\end{equation}
This does not depend on the choices: if $\psi_1\Delta=\psi_1'\Delta$, then $(\psi_1-\psi_1')\psi_2\Delta=\psi_2(\psi_1-\psi_1')\Delta=0$ because $\mathscr A$ is commutative. Thus $\Ann_{\mathscr A}(\Delta)$ is an ideal, $(\DHarm_m,\star)$ is a commutative and associative algebra with unit $\Delta$, and evaluation is an algebra isomorphism $\mathsf A_m\cong(\DHarm_m,\star)$. The product satisfies $\DHarm_m^{N-a,b}\star\DHarm_m^{N-a',b'}\subseteq\DHarm_m^{N-a-a',b+b'}$.

Let $t_i$ be the image of the first Chern class of the $i$-th tautological line bundle (Section~\ref{sec:taylor}), and let $\xi_r$ be the class constructed in the proof of Proposition~\ref{prop:surjection}; in particular, $\xi_1$ is the Poisson bivector $\tau$. We are ready to state the main result of this paper. 

\begin{thm}\label{thm:main}
\begin{enumerate}
\item[(i)] There is an isomorphism\footnote{Strictly speaking, this isomorphism is the Taylor map $\TT$ of Section~\ref{sec:taylor}, followed by the identification of its image with $\mathsf A_m$ in Proposition~\ref{prop:surjection}.} of bigraded algebras $\TT: \zl_0^G\to\mathsf A_m$. 
Its inverse is
\[
 \mathsf A_m\xrightarrow{\ \cong\ }\zl_0^G,\qquad
 \partial_{x_i}\longmapsto t_i,\qquad E_r\longmapsto \xi_r .
\]
\item[(ii)] The map $z\mapsto\TT(z)\Delta$ is an isomorphism of algebras
\[
 \zl_0^G\xrightarrow{\ \cong \ }(\DHarm_m,\star)\cong(\DC_m^\vee,\star),
\]
from bidegree $(a,b)$ to bidegree $(N-a,b)$. It sends $t_i\mapsto\partial_{x_i}\Delta$ and $\xi_r\mapsto E_r\Delta$, in particular $\tau\mapsto\sum_iy_i\partial_{x_i}\Delta$.
\item[(iii)] $\dim (\zl_0^G)^{a,b}=\dim(\DC_m)^{N-a,b}$ and $\dim\zl_0^G=(m+1)^{m-1}$. The socle of $\zl_0^G$ is $\bigoplus_b(\zl_0^G)^{N,b}$ and has dimension $m!$. Restriction to the zero section is injective on $\zl_0^G$.
\end{enumerate}
\end{thm}

The grading reflection comes from applying an operator to $\Delta$, which starts in bidegree $(N,0)$. Earlier affine Springer constructions give invariant subalgebras and lower bounds \cite{BBASV,HKL}. The assertion for the full center involves a further geometric condition, given in Section~\ref{sec:normal}. We will discuss singular block cases in a sequel to this paper.

\begin{rem}\label{rem:star}
\begin{enumerate}
\item[(a)] The operators in \eqref{eq:star} must be taken in the commutative algebra $\mathscr A$. The derivatives $\partial_{y_i}$ also preserve $\DHarm_m$, but in the algebra generated by $\mathscr A$ and the $\partial_{y_i}$ the annihilator of $\Delta$ is only a left ideal, and the formula is no longer well defined. For $m=2$, $\partial_{y_1}\Delta=0$ while $(\partial_{y_1}E_1)\Delta=\partial_{x_1}\Delta=1$.
\item[(b)] Theorem~\ref{thm:dual}, Corollary~\ref{cor:fiber} and the apolar pairing \eqref{eq:apolar} give a $G$-equivariant linear isomorphism $\zl_0^G\cong(\DF_m^G)^\vee\cong\DC_m^\vee\cong\DHarm_m$. We do not show that it agrees with the map in Theorem~\ref{thm:main}(ii), or that it is multiplicative for $\star$. The product $\star$ comes from the Taylor map $\mathbf{T}$, and the product on $\DC_m$ is a different commutative algebra structure.
\item[(c)] The socle of $\DC_m$ is dual to $\DHarm_m/(\partial_{\ux},\partial_{\uy})\DHarm_m$, the space of minimal generators of $\DHarm_m$ under differentiation. By Haiman's operator theorem \cite[Thm.~4.2]{Haiman}, $\DHarm_m$ is generated over $\C[\partial_{x_1},\ldots,\partial_{x_m}]$ by the polynomials $E_{r_1}\cdots E_{r_k}\Delta$. These are $\W_m$-alternating, since each $E_r$ commutes with $\W_m$. Hence the space of minimal generators is a quotient of the alternating part of $\DHarm_m$, whose dimension is the Catalan number $\frac{1}{m+1}\binom{2m}{m}$ \cite[Cor.~3.14]{Haiman}, and
\[
 \dim\operatorname{Soc}(\DC_m)\le\frac{1}{m+1}\binom{2m}{m}<m!=\dim\operatorname{Soc}(\DHarm_m,\star)\qquad(m\ge3).
\]
Thus $(\DHarm_m,\star)\not\cong\DC_m$ as algebras for all $m\ge3$. For $m=2$ both are $\C[x,y]/(x,y)^2$. For $m=3,4$ a computer calculation in exact arithmetic gives $\dim\operatorname{Soc}(\DC_m)=5$ and $14$, so the first inequality is an equality in these cases.
\end{enumerate}
\end{rem}

\begin{rem}\label{rem:todd}
The ordinary Hodge Todd factor in \eqref{eq:hkr} simplifies for the full flag variety (see \cite[Prop 4.3]{Hem}), in particular the multiplication is untwisted (\cite[Cor 4.4]{Hem}) for the principal block. For singular blocks, in general the twist is nontrivial. 
\end{rem}

\section{The Taylor map and its image}\label{sec:taylor}
Write $\Omega_{\cB}^i:=\wedge^i \Omega_\cB$ and $\mathsf C_m=\bigoplus_i\mH^i(\cB,\Omega_{\cB}^i)$. Let $c_i\in\mH^1(\cB,\Omega_{\cB})$ be the diagonal components of the extension class $\varepsilon$ of
\[
 0\longrightarrow G\times^B\fb\longrightarrow\g\otimes\OO_{\cB}
    \longrightarrow T_{\cB}\longrightarrow0.
\]
This sequence is the Atiyah sequence of the principal $B$-bundle $G\to \cB$. Here $\epsilon_i:B\to\bG$ is the $i$-th diagonal entry of $\mathrm{GL}_m(\C)$. Pushing the sequence out along the differential of $\epsilon_i$ gives the Atiyah extension of the line bundle $L_i=G\times^B\C_{\epsilon_i}$. Hence $c_i=\pm\operatorname{at}(L_i)$, with one sign for all $i$. 
In other words, up to this common sign, $c_i$ is the first Chern class of $L_i$ in Hodge cohomology. 
 In \v Cech form $c_i$ is represented by the closed forms $\pm\,d\log \phi_{\alpha\beta}$, where $\phi_{\alpha\beta}$ are the transition functions of $L_i$. 
With this common sign, Borel's presentation \cite{Borel} gives $\mathsf C_m=\C[c_1,\ldots,c_m]/(e_1(\uc),\ldots,e_m(\uc))$. In particular, $c_i^m=0$. Since $\epsilon_1\cdots\epsilon_m=1$ on $B\subset\SL_m$, we have $\sum_ic_i=0$, which is the relation $e_1(\uc)=0$. Products of matrices below are taken in $\End(\C^m)$. 

\begin{lem}\label{lem:trace}
For every $s\ge1$, $\sum_i c_i^{\smile s}=0$ in $\mH^s(\cB,\Omega_{\cB}^{\otimes s})$.
\end{lem}
\begin{proof}
Consider the map $(G\times^B\fb)^{\otimes s}\to\OO_{\cB}$ given by the trace of the product of $s$ matrices. On upper triangular matrices, it is the sum over $i$ of the $s$-th tensor powers of the $i$-th diagonal-entry map. Applied to $\varepsilon^{\smile s}$, it therefore gives $\sum_ic_i^{\smile s}$. The same map is the restriction of the trace of a product on $(\g\otimes\OO_{\cB})^{\otimes s}$, computed in $\mathfrak{gl}_m$. The pushforward of $\varepsilon$ along the inclusion $G\times^B\fb\to\g\otimes\OO_{\cB}$ is zero, since this inclusion is the first map of the extension. By naturality of cup products, the pushforward of $\varepsilon^{\smile s}$ is zero as well. This proves the identity in $\Omega_{\cB}^{\otimes s}$, before antisymmetrization.
\end{proof}

Let $\omega$ be the canonical symplectic form on $\Ntilde=T^*\cB$, let $\omega^\flat:T_{\Ntilde}\to\Omega_{\Ntilde}$ be $v\mapsto\iota_v\omega$, and let $\tau^\sharp=(\omega^\flat)^{-1}:\Omega_{\Ntilde}\to T_{\Ntilde}$ be contraction with the Poisson bivector $\tau$. It identifies $\pi^*\Omega_{\cB}$ with the vertical vector fields, and we extend it to exterior powers. Put $t_i=\tau^\sharp\pi^*c_i$, $c_{\uy}=\sum_i y_i c_i$, where $\uy=(y_1,\ldots,y_m)$ are formal variables, $D_{\uy}=\iota_{\pi^*c_{\uy}}$, and $D_i=\iota_{\pi^*c_i}$. These contractions are commuting derivations of bidegree $(0,-1)$. Indeed, the odd signs from the cup product and from contraction cancel. Consider a graded piece of $\pi_*\wedge^jT_{\Ntilde}$ with $k_{\mathrm v}$ vertical vectors, $k_{\mathrm h}$ horizontal vectors and coefficients of polynomial degree $\delta$ along the fibers. One has
\[
 j=k_{\mathrm v}+k_{\mathrm h},\qquad -i-j=2\delta-2k_{\mathrm v},\qquad a=k_{\mathrm v}-\delta,\qquad b=k_{\mathrm h}+\delta.
\]
Hence $i=k_{\mathrm v}-k_{\mathrm h}-2\delta$. Since $i\ge0$ we get $b\le a$, and $a\le k_{\mathrm v}\le N$. Thus $0\le b\le a\le N$ on every nonzero summand of $\zl_0$. If $b=0$, then $k_{\mathrm h}=\delta=0$, $k_{\mathrm v}=i=j$, and the only contributing piece is the subbundle $(\pi_*\wedge^jT_{\Ntilde})_{-2j}=\wedge^j\pi^*\Omega_{\cB}$ of vertical polyvectors. Hence the $b=0$ edge is exactly $\mathsf C_m$. Hereafter, we identify $c_i$ on this edge with $t_i$. Projection to this edge after exponentiation defines a ring map
\begin{equation}\label{eq:Taylor-map}
 \TT:\zl_0^G\longrightarrow \mathsf C_m[\uy],\qquad
 \TT(z)=\operatorname{pr}_{b=0}\exp(D_{\uy})z ,
\end{equation}
where $\mathsf C_m[\uy]=\mathsf C_m\otimes\C[y_1,\ldots,y_m]$.
It is multiplicative because $\exp(D_{\uy})$ is, and because projection to $b=0$ is multiplicative when $b\ge0$. For a class of second degree $b$, this is $D_{\uy}^b z/b!$. We call $\TT$ the \emph{Taylor map}: writing $D^\alpha=D_1^{\alpha_1}\cdots D_m^{\alpha_m}$, one has
\[
 \TT(z)=\sum_{\alpha}\frac{\uy^\alpha}{\alpha!}\operatorname{pr}_{b=0}D^\alpha z,
\]
the Taylor series in $\uy$ of $z$ along the commuting derivations $D_i$. In particular $\TT(t_i)=t_i$ and $\TT(\tau)=P_1$, where $P_r=\sum_i y_i t_i^r$. Since $\sum_ic_i=0$, the operator $D_{\uy}$, and hence $\TT$, is unchanged under $\uy\mapsto \uy+s(1,\ldots,1)$; we nevertheless keep all $m$ variables, as in $\C[\ux,\uy]$. The same formula defines a $G$-equivariant ring map on all of $\zl_0$. Its target is a trivial $G$-module, and the argument below applies verbatim, so the whole center also maps onto the image described in Proposition~\ref{prop:surjection}.

\begin{lem}\label{lem:eval}
Evaluation $\psi\mapsto \psi\Delta$ is a linear isomorphism $\mathsf A_m\to\DHarm_m$. It sends bidegree $(a,b)$ to bidegree $(N-a,b)$.
\end{lem}
\begin{proof}
It is injective by the definition of $\mathsf A_m$, and the degree statement holds because $\Delta$ has bidegree $(N,0)$. The polarized power sums $s_{j,k}=\sum_i\partial_{x_i}^j\partial_{y_i}^k$ with $j+k\ge1$ generate the ideal of positive-degree invariants \cite{Weyl}, so $\DHarm_m$ is their common kernel. They commute with every $\partial_{x_j}$, and $[s_{j,k},E_r]=k\,s_{j+r,k-1}$. Hence $\DHarm_m$ is stable under $\mathscr A$, and since $\Delta\in\DHarm_m$ the image lies in $\DHarm_m$. Haiman's operator theorem \cite[Thm.~4.2]{Haiman} states that $\Delta$ generates $\DHarm_m$ as a module over $\C[\partial_{x_1},\ldots,\partial_{x_m},E_1,\ldots,E_{m-1}]$, which is $\mathscr A$. Hence the map is onto.
\end{proof}

\begin{prop}\label{prop:surjection}
The image of $\TT$ is the subalgebra $\mathsf C_m[P_1,\ldots,P_{m-1}]\cong\mathsf A_m$.
\end{prop}
\begin{proof}
For $j\ge0$, $k\ge1$, Lemma~\ref{lem:trace} gives $\sum_i t_i^jD_i^k=0$ as an operator on $\zl_0$. Indeed, each summand is the cup product with the $(j+k)$-th tensor power of $\pi^*c_i$, followed by a fixed bundle map: apply $\tau^\sharp$ to $j$ factors and wedge, and contract with the other $k$. Differentiation in $y_i$ intertwines $\TT$ and $D_i$. Hence, the image is killed by every $\sum_i t_i^j\partial_{y_i}^k$.

Let $\Theta:\mathsf C_m[\uy]\to\C[\ux,\uy]$ be the linear map $\Theta\bigl(\sum_\alpha \uy^\alpha u_\alpha\bigr)=\sum_\alpha \uy^\alpha\,u_\alpha(\partial_{\ux})\Delta$, where $u_\alpha\in\mathsf C_m=\C[\ut]/(e_1(\ut),\ldots,e_m(\ut))$ acts through $t_i\mapsto\partial_{x_i}$. Thus the $\ux$-variables come from the Chern classes $c_i$, through $t_i\mapsto\partial_{x_i}$, and the $\uy$-variables are the contraction parameters, which by the Kodaira--Spencer computation below are coordinates on the base $\h$ of the deformation $\widetilde\g\to\h$. It is injective by the classical harmonic realization of the coinvariant ring. The displayed annihilators become all mixed polarized power sums $\sum_i\partial_{x_i}^j\partial_{y_i}^k$ with $k\ge1$. The pure $\ux$ power sums already annihilate the image. Over $\C$, the polarized power sums generate the multisymmetric invariants \cite{Weyl}, hence the ideal of positive-degree invariants. Therefore, $\Theta$ maps the common kernel into the diagonal harmonics. Conversely, $\Theta(P_r f)=E_r\Theta(f)$ and $\Theta(t_i f)=\partial_{x_i}\Theta(f)$. Hence, $\Theta(\mathsf C_m[P_1,\ldots,P_{m-1}])=\mathscr A\Delta$, which is all of $\DHarm_m$ by Lemma~\ref{lem:eval}. Since $\Theta$ is injective, the common kernel is $\mathsf C_m[P_1,\ldots,P_{m-1}]$, and the intertwining formulas identify the kernel of $\mathscr A\to\mathsf C_m[P_1,\ldots,P_{m-1}]$, $\partial_{x_i}\mapsto t_i$, $E_r\mapsto P_r$, with $\Ann_{\mathscr A}(\Delta)$. This gives $\mathsf C_m[P_1,\ldots,P_{m-1}]\cong\mathsf A_m$, under which $\Theta$ becomes evaluation at $\Delta$. It remains to lift each $P_r$ through $\TT$.

Consider $\widetilde\g=G\times^B\fb\to\h=\fb/\fn$, a smooth family with zero fiber $\Ntilde$. Let $\sigma$ be its tautological matrix, with diagonal entries $\sigma_i$. The class $\xi_r$ to be constructed has bidegree $(r,1)$, so it lies in $\mH^{r-1}(\Ntilde,\wedge^{r+1}T_{\Ntilde})_{-2r}$. On $\Ntilde$, $\omega^\flat$ identifies this group with $\mH^{r-1}(\Ntilde,\Omega_{\Ntilde}^{r+1})_2$. The Kodaira--Spencer class of $v\in\h$ is the vertical class corresponding to $c_v$, up to a sign independent of $v$. Indeed, $\widetilde\g\to \cB$ is the vector bundle $G\times^B\fb$ and $\Ntilde$ is its subbundle $G\times^B\fn$. The normal sequence of $\Ntilde\subset\widetilde\g$ therefore contains the vertical subsequence
\[
 0\to\pi^*(G\times^B\fn)\to\pi^*(G\times^B\fb)\to\pi^*(\h\otimes\OO_{\cB})\to0,
\]
whose class maps to the Kodaira--Spencer class. Under the trace form $G\times^B\fn\cong\Omega_{\cB}$, and the class of $0\to G\times^B\fn\to G\times^B\fb\to\h\otimes\OO_{\cB}\to0$ is the transpose of the pushout of $\varepsilon$ along $\fb\to\h$, which defines the $c_i$. Thus contraction by $D_v$ on polyvectors corresponds to contraction by this Kodaira--Spencer class on forms. We fix this sign once and for all.

Filter $\Omega_{\widetilde\g}^{r+1}|_{\Ntilde}$ by the number of conormal factors and quotient by the second filtration step. The resulting extension has kernel $\h^*\otimes\Omega_{\Ntilde}^r$ and quotient $\Omega_{\Ntilde}^{r+1}$. Its boundary is contraction with the Kodaira--Spencer map, as follows by taking exterior powers of local splittings modulo two conormal factors. To obtain $P_r$ in its image, it suffices that $\sum_i d\sigma_i\wedge c_i^r$ vanish after restriction to this quotient. On $\widetilde\g$ already,
\[
 \sum_i \sigma_i c_i^r=\Tr(\sigma\,\varepsilon^r)=0
       \quad\text{in }\mH^r(\widetilde\g,\Omega^r_{\widetilde\g}).
\]
In this identity the class is pulled back and matrix factors are multiplied in $\mathfrak{gl}_m$. Upper triangularity gives the first equality, and the vanishing of the pushforward of $\varepsilon$ used in Lemma~\ref{lem:trace} gives the second. Apply the de Rham differential $d$, a map of sheaves of $\C$-vector spaces, to \v Cech representatives. The $c_i$ are represented by closed logarithmic forms, so $d(\sum_i\sigma_ic_i^r)=\sum_id\sigma_i\wedge c_i^r$ on cocycles, and the desired vanishing follows. Exactness gives a lift. Taking the weight-$2$, $G$-invariant component preserves it by reductivity. Transport back to polyvectors to obtain $D_v\xi_r=\sum_iv_it_i^r$ for $v\in\h$. Both sides are linear in $v$ and vanish for $v=(1,\ldots,1)$, since $\sum_ic_i=0$ and $\sum_it_i^r=0$. As $\C^m=\h\oplus\C(1,\ldots,1)$, it follows that $D_{\uy}\xi_r=P_r$. These classes have $b=1$, hence $\TT(\xi_r)=P_r$. For $r=1$ take $\xi_1=\tau$.
\end{proof}

\section{Functions on the isospectral fiber}\label{sec:fiber}
Let $\W_m$ act on $\h^2$ diagonally. The commuting variety of $\g$ is the reduced closed subvariety
\[
 \Com=\{(X,Y)\in\g^2:[X,Y]=0\}_{\mathrm{red}}\subset\g^2 .
\]
A commuting pair can be conjugated into $\fb^2$, and the $\W_m$-orbit of its pair of diagonals does not depend on the choice. This defines the joint spectrum map $\Com\to\h^2/\W_m$. It is a morphism: by the polarization theorem \cite{Weyl}, $\C[\h^2]^{\W_m}$ is generated by the polarized power sums $\sum_ix_i^ky_i^l$, and the joint spectrum map pulls back each of them to the restriction of $\Tr(X^kY^l)$. Set
\[
 \Xiso=(\Com\times_{\h^2/\W_m}\h^2)_{\mathrm{red}},\qquad
 \DF_m=\C[\Xn]\big/\left(\C[\g^2]_+\cdot\C[\Xn] \right).
\]
Here $\Xiso$ is the reduced isospectral commuting variety, $\Xn$ is its normalization, and $\DF_m$ is the coordinate ring of the fiber of $\Xn$ over the origin of $\g^2$. The notation $\DF_m$ refers to the derived fiber $\cF_0$ introduced next, whose degree-zero functions it computes (Corollary~\ref{cor:fiber}).
For $\mathfrak a=\fb,\g$ let $\mathrm K_{\mathfrak a}$ be the Koszul algebra of the Lie bracket $[\mbox{-},\mbox{-}]:\mathfrak a^2\to\mathfrak a$, with the exterior generators in degree $-1$. Write $\Com_{\mathfrak a}^{\rm der}=\Spec \mathrm K_{\mathfrak a}$ as a dg scheme. The derived scheme
\[
 \cF_0=(G\times^B \Com_{\fb}^{\rm der})\times^{\mathrm R}_{\Com_{\g}^{\rm der}}\{0\}
\]
will mediate between $\DF_m$ and the center.

We also recall a more concrete description of $\cF_0$ due to Ginzburg. The Grothendieck--Springer resolution $\widetilde{\g}=G\times^B\fb$ of Section~\ref{sec:taylor} consists of pairs $(X,F_\bullet)$ of $X\in\g$ and a full flag $F_\bullet$ with $X F_i\subset F_i$ for every $i$. Form the fiber product
\[
 \mathcal V=\widetilde{\g}\times_{\cB}\widetilde{\g}\cong G\times^{B}(\fb\oplus\fb)
     \cong \{ (X,Y,F_\bullet)\mid X,Y\in \g \text{ preserve } F_\bullet\} .
\]
Thus a point $(X,Y,F_\bullet)$ of $\mathcal V$ gives a pair of upper triangular matrices in a basis adapted to $F_\bullet$, and their commutator $[X,Y]$ can be nonzero. Let $\mathcal V_0\subset \mathcal V$ be the ordinary zero locus of that commutator. There is a map of reduced varieties
\[
 (\mathcal V_0)_{\re}\longrightarrow \Xiso,\qquad
 (X,Y,F_\bullet)\longmapsto
 \big(X,Y,((X|_{F_i/F_{i-1}},Y|_{F_i/F_{i-1}}))_{i=1}^m\big),
\]
where each endomorphism of a line is read as its scalar. This is the map of Ginzburg used in the proof of Corollary~\ref{cor:fiber}.
If $X$ has distinct eigenvalues, each eigenspace is a line stable under
$Y$. An ordering determines the flag by successively summing the first
$i$ lines. At $(X,Y)=(0,0)$ the ordered list consists entirely of
zeros, while every full flag lies above it. The choice of a flag
resolves the ambiguity of ordering on the generic locus but adds
geometric data over collisions. Every ordering is realized: in the
joint generalized eigenspace for the first requested character, choose
a common eigenvector, then proceed on the quotient.

Let $\pi_{\mathcal V}:\mathcal V\to\cB$ be the projection $\pi_{\mathcal V}(X,Y,F_\bullet)=F_\bullet$. At a point
of $\mathcal V$ the commutator $[X,Y]$ acts on each $F_i/F_{i-1}$ by zero.
Consequently $[X,Y]F_i\subset F_{i-1}$ for every $i$, so that $\kappa(X,Y,F_\bullet)=[X,Y]$ defines a section $\kappa$ of
the bundle $E=\pi_{\mathcal V}^*(G\times^B\fn)$, which the trace form identifies with $\pi_{\mathcal V}^*\Omega_{\cB}$.
In a basis of $\C^m$ adapted to $F_\bullet$, $[X,Y]$ is a strictly upper triangular matrix.
On a chart trivializing $E$, its $N$ entries above the diagonal, say $f_1,\ldots,f_N$, are local
equations defining $\mathcal V_0$ as a closed subscheme of $\mathcal V$:
their simultaneous vanishing says exactly that $XY=YX$.

Form the Koszul complex $\mathrm K(\kappa)=(\bigwedge^\bullet E^\vee,\iota_\kappa)$ on $\mathcal V$, with
$\bigwedge^j E^\vee$ in degree $-j$. The last differential sends a
covector $\eta$ to the function $(X,Y,F_\bullet)\mapsto\eta(\kappa(X,Y,F_\bullet))$. Its image
is the ideal $(f_1,\ldots,f_N)$, so for the inclusion
$\jmath:\mathcal V_0\hookrightarrow\mathcal V$ we always have, locally, the isomorphism of sheaves
\[
 \mathcal H^0(\mathrm K(\kappa))\cong \OO_{\mathcal V}/(f_1,\ldots,f_N)
      =\jmath_*\OO_{\mathcal V_0}.
\]
For this complex to resolve $\jmath_*\OO_{\mathcal V_0}$, its negative
cohomology sheaves must also vanish. This holds when the local equations
form a regular sequence. In general, $\mathrm K(\kappa)$ is the structure sheaf of the
derived zero locus of $\kappa$, the derived intersection of the graph of $\kappa$
with the zero section of $E$. The derived scheme $G\times^B\Com_{\fb}^{\rm der}$ is the derived zero locus of the full bracket, a section of $\pi_{\mathcal V}^*(G\times^B\fb)$; its structure sheaf has a finite filtration with associated graded $\mathrm K(\kappa)\otimes\wedge^\bullet\h^*[\bullet]$ (see the proof below). The derived fiber $\cF_0$ is obtained from it by the derived base change to the origin of $\g^2$, that is, to $(X,Y)=(0,0)$. In particular, the underlying reduced scheme of $\cF_0$ is $\cB$, while its functions in degree zero form the finite-dimensional ring $\DF_m$.

Since $\kappa$ is bilinear in $(X,Y)$, the complex $\mathrm K(\kappa)$ is bigraded, with $E^\vee$ in bidegree $(1,1)$; the two gradings scale $X$ and $Y$ independently. The following theorem of Ginzburg is the geometric input of this section.

\begin{thm}[{Ginzburg \cite[Cor.~4.5.3]{Gin}}]\label{thm:ginzburg}
There is an isomorphism of $G$-equivariant bigraded algebras
\[
 \mH^0\RG(\mathcal V,\mathrm K(\kappa))\cong\C[\Xn],\qquad
 \mH^j\RG(\mathcal V,\mathrm K(\kappa))=0\quad(j\ne0).
\]
Under this isomorphism, functions on $\Xiso$ pull back along the map $(\mathcal V_0)_{\re}\to\Xiso$ above.
\end{thm}
Ginzburg states the theorem for an arbitrary complex connected reductive group $G$, with $\mathcal V=G\times^B(\fb\oplus\fb)$ and the isospectral commuting variety defined through the quotient of $\h^2$ by the Weyl group, which is $\W_m$ here. We use it only for $G=\SL_m(\C)$.

\begin{cor}\label{cor:fiber}
There is a $G$-equivariant algebra isomorphism
\[
 \mH^0\RG(\cF_0,\OO_{\cF_0})\cong\C[\Xn]\otimes_{\C[\g^2]}\C=\DF_m,
\]
and restriction of Cartan coordinates induces a surjection $\DC_m\twoheadrightarrow\DF_m^G$.
\end{cor}
\begin{proof}
The bracket on $\fb$ lands in $\fn$, and $\mathrm K(\kappa)$ is the Koszul complex of the bracket with target $\fn$. By Theorem~\ref{thm:ginzburg}, its derived global sections are $\C[\Xn]$, in degree zero alone. By the last assertion of Theorem~\ref{thm:ginzburg}, the diagonal entries of $X$ and $Y$ in a basis adapted to $F_\bullet$, which we call Cartan coordinates, are the pullbacks of the coordinates of $\h^2$ along $\Xiso\to\h^2$. For target $\fb$, filter by powers of the ideal generated by $\h^*[1]\subset\fb^*[1]$. Its $k$-th associated graded is the smaller Koszul complex tensored with $\wedge^k\h^*[k]$, since the differential kills $\h^*$. The finite filtration therefore gives a connective derived global section algebra with zeroth cohomology $\C[\Xn]$. Here connective means cohomology in degrees $\le0$.

Derived base change to $0$ tensors these sections with $\C$ over $\mathrm K_{\g}$. This follows from the projection formula over the affine base, or from a finite affine cover of the flag variety with affine intersections and flat resolutions for the tensor product. For connective algebras and modules $\mH^0$ commutes with this derived tensor product. The resulting ordinary quotient is $\DF_m$.

For invariants before base change, one can use the relative Lie algebra complex for $B$. Its degree-zero terms are $(\wedge^j\fn^*\otimes \mathrm K_{\fb}^{-j})^{T_0}$. Weights of $\fb^*$ are zero or negative roots, and those of $\fn^*$ are strictly negative. Thus only $j=0$ survives and Cartan-coordinate polynomials span. They are cocycles. Hence $\C[\h^2]\to\C[\Xn]^G$ is onto, and exactness of $G$-invariants gives a surjection $\C[\h^2]\to\DF_m^G$. Each $\Tr(X^kY^l)$, for $k+l>0$, vanishes at the origin of $\g^2$, so its image in $\DF_m$ is zero. On an upper triangular pair it restricts to the polarized power sum $\sum_ix_i^ky_i^l$ of the Cartan coordinates. Over $\C$ these power sums generate $\C[\h^2]^{\W_m}_+$ as an ideal \cite{Weyl}. By the description $\DC_m\cong\C[\h^2]/(\C[\h^2]^{\W_m}_+)$ in Section~\ref{sec:main}, this gives the asserted surjection.
\end{proof}

\begin{ex}[$m=2$]\label{ex:sl2}
Here $N=1$ and $\cB=\mathbb P^1$. The Cartan subalgebra is $\h=\{\operatorname{diag}(a,-a)\}$, so $\h^2\cong\C^2$ with coordinates $(x,y)$, and $\W_2$ acts by $-1$. Thus $\C[\h^2]^{\W_2}=\C[x^2,xy,y^2]$ and
\[
 \DC_2=\C[x,y]/(x^2,xy,y^2)
\]
has basis $1,x,y$ in bidegrees $(0,0),(1,0),(0,1)$.

Two elements of $\s_2$ commute exactly when they are linearly dependent, so $\Com=\{(sZ,tZ)\}$ has dimension $4=\dim\g+\operatorname{rank}\g$. If $Z$ has eigenvalues $\pm\nu$, the joint eigenvalue pairs are $\pm(s\nu,t\nu)$. A point of $\Xiso$ is a commuting pair together with one of these two pairs, and on $\Xiso$
\[
 x^2=-\det X,\qquad y^2=-\det Y,\qquad xy=\tfrac12\Tr(XY).
\]
The function $x$ is a square root of $-\det X$; it is not a polynomial in the matrix entries.

In the Borel model, write
\[
 X=\begin{pmatrix}a&b\\0&-a\end{pmatrix},\qquad
 Y=\begin{pmatrix}c&d\\0&-c\end{pmatrix},\qquad
 [X,Y]=\begin{pmatrix}0&2(ad-bc)\\0&0\end{pmatrix}.
\]
The Koszul complex with target $\fn$ has one odd generator $\eta$ with $d\eta=2(ad-bc)$. By Ginzburg's theorem, its derived global sections over $\mathbb P^1$ are $\C[\Xn]$ in degree zero, and the diagonal entries $a,c$ become $x,y$. Thus the choice of a flag is what orders the eigenvalues: the line of the flag selects the first eigenvalue pair. The target $\fb$ adds one odd generator $\zeta$ with $d\zeta=0$, which only contributes in degree $-1$.

The diagonal torus gives $a,c$ weight zero and $b,d$ nonzero weight, so torus-invariant functions involve only $a$ and $c$. The traces $\Tr(X^2)$, $\Tr(XY)$, $\Tr(Y^2)$ vanish at the zero pair and restrict to $2a^2,2ac,2c^2$. Hence $x^2=xy=y^2=0$ in $\DF_2$ and $\DC_2\twoheadrightarrow\DF_2^G$. The classes of $x$ and $y$ are independent: in degree one, $\C[\g^2]_+\C[\Xn]$ consists of linear forms in the matrix entries, and no nonzero $\alpha x+\beta y$ is such a form, because its square $-\alpha^2\det X-\beta^2\det Y+\alpha\beta\Tr(XY)=-\det(\alpha X+\beta Y)$ restricts on the pairs $(Z,0)$ and $(0,Z)$ of $\Com$ to $-\alpha^2\det Z$ and $-\beta^2\det Z$, neither of which is the square of a linear form. So $\DF_2^G=\DC_2$ is three-dimensional.

On the center side, $\zl_0$ has basis $1$, $t$ and $\tau$ in bidegrees $(0,0)$, $(1,0)$ and $(1,1)$, where $t$ is the first Chern class of $\OO(1)$ and $\tau$ is the Poisson bivector on $T^*\mathbb P^1$. It is $G$-invariant \cite[\S3]{LQderived} (see also \cite{Atlas}), so $\Xiso$ is normal by Corollary~\ref{cor:normal} and $\DF_2=\DF_2^G$. Theorem~\ref{thm:main}(iii) matches bidegree $(a,b)$ of $\zl_0^G$ with bidegree $(1-a,b)$ of $\DC_2$, so $1,t,\tau$ correspond to $x,1,y$. In the operator model $\Delta=x_1-x_2$, $\partial_{x_1}\Delta=1$ and $E_1\Delta=y_1-y_2$, and $t^2=t\tau=\tau^2=0$. For $m=2$ the rings $\zl_0^G\cong \mathsf A_2$ and $\DC_2$ are even isomorphic as algebras, both with square-zero maximal ideal. The two multiplications first differ for $m=3$, where the cube of the maximal ideal has dimension $6$ in $\mathsf A_3$ and $4$ in $\DC_3$ (see also Remark~\ref{rem:star}).
\end{ex}

\section{Hochschild homology and cohomology duality}\label{sec:duality}
The main result of this section is motivated by an algebraic isomorphism on the side of the small quantum group. A finite-dimensional Hopf algebra is a Frobenius algebra, and for $\ul=\ul_q(\s_m)$ this gives an isomorphism of graded vector spaces $\HH^\bullet(\ul)\cong\HH_{-\bullet}(\ul)^\vee$ \cite[Lem.~3.7]{LQderived}, deduced from the ad-invariance of the Radford isomorphism. In degree zero it identifies the center of $\ul$ with the dual of $\HH_0(\ul)=\ul/[\ul,\ul]$. Restricting to the principal block and transporting the right-hand side through the derived equivalence of \cite{ABG,BL} would give $\zl_0\cong\HH_0(\mathsf u_0)^\vee$ directly. This route would require the duality to respect the block decomposition and the $\g$-action of \cite[Cor.~3.8]{LQderived}, and to be compatible with the derived equivalence, and this was not verified in \cite{LQderived}. Instead, we prove the corresponding statement on the coherent side, where the weight grading and the $G$-action can be tracked at every step. From this point of view, the argument below computes $\HH_0(\mathsf u_0)$ geometrically, as functions on the derived double loop space of $\cB$.

\begin{thm}\label{thm:dual}
There is an isomorphism $\zl_0\cong\DF_m^\vee$ of finite-dimensional $G$-modules.
\end{thm}

\paragraph{Outline.}
The proof is a chain of identifications, one for each of the following paragraphs. In \eqref{eq:hkr} the summand $\bigoplus_{i+j=n}\mH^i(\Ntilde,\wedge^jT_{\Ntilde})_{-n}$ is the part of Hochschild cohomology of $\Ntilde$ in degree $n$ and weight $-n$. For each $n$ we prove
\begin{equation}\label{eq:chain}
 \HH^n(\Perf\Ntilde)_{-n}
 \overset{\eqref{eq:completion}}{\cong}\HH^n(\Perf_{\cB}(\Ntilde))_{-n}
 \overset{\eqref{eq:shear}}{\cong}\HH^0(\Perf\Lo)_{-n}
 \overset{\eqref{eq:pair}}{\cong}\big(\HH_0(\Perf\Lo)_{n-2N}\big)^\vee ,
\end{equation}
where $\Lo=T_{\cB}[-1]$ is the odd tangent bundle of $\cB$. The Hochschild cohomology of $\Ntilde=T^*\cB$ in degree $n$ and $\bG$-weight $\mu$ with $n+\mu=0$ only sees a neighborhood of the zero section (\eqref{eq:completion}); Koszul duality at the zero section turns it into degree-zero Hochschild cohomology of $\Lo$, which is the derived loop space $L\cB$ (\eqref{eq:shear} and \eqref{eq:loopHKR}); and the trace pairing on the proper derived scheme $\Lo$ turns degree-zero Hochschild cohomology into the dual of degree-zero Hochschild homology (\eqref{eq:pair}). Hochschild homology of $\Perf L\cB$ is computed by functions on the loop space of $L\cB$, that is, on $\Map(T^2,\cB)$. A local system on the torus $T^2$ is a pair of commuting holonomies, and for the flag variety this identifies $\Map(T^2,\cB)$ with the derived fiber $\cF_0$ of Section~\ref{sec:fiber}. Corollary~\ref{cor:fiber} then computes its degree-zero functions as $\DF_m$.

We keep the internal character and the cohomological degree separate throughout. For a graded complex $V$ set $(V\langle d\rangle)_w=V_{w+d}$. Thus a degree-zero map into a target twisted by $\langle d\rangle$ records weight $d$ before twisting. All Hochschild constructions below are relative to $B\bG$, or equivalently use graded maps of every weight. Subscripts on $\HH$ denote homology and superscripts denote cohomology.

\paragraph{Loops and the torus.}We collect the concepts and facts about loop spaces used below for completeness. None of them is new; see \cite[\S\S1--2]{BFN} and \cite[\S\S1.3, 1.8]{BN}.

A homotopy fiber product remembers how two images agree. For maps of spaces $\mathcal U\to\mathcal Y\leftarrow\mathcal W$, a model of $\mathcal U\times^h_{\mathcal Y}\mathcal W$ consists of triples $(u_0,w_0,\gamma)$, where $\gamma$ is a path in $\mathcal Y$ from the image of $u_0$ to the image of $w_0$. When $\mathcal U=\mathcal W=\mathrm{pt}$ map to the same point $y$ this is the based loop space $\Omega_y\mathcal Y$. When $\mathcal U=\mathcal W=\mathcal Y$ and both maps to $\mathcal Y\times\mathcal Y$ are the diagonal it is the free loop space $L\mathcal Y=\Map(S^1,\mathcal Y)$: cutting the circle at a point leaves an interval, and the fiber product glues its two ends.

\textit{Classifying stacks.}
Let $K$ be an algebraic group and $BK=[\mathrm{pt}/K]$. Then $\Omega BK\simeq K$, while forgetting the base point gives the conjugation quotient
\[
 LBK\simeq[K/K].
\]
Indeed, on the interval obtained by cutting the circle, a local system is determined by one right $K$-torsor $Q$, and gluing the ends gives an equivariant automorphism $\phi$ of $Q$. A frame $e\in Q$ determines $k\in K$ by $\phi(e)=ek$, and a different choice of frame $ek'$ gives $\phi(ek')=(ek')(k'^{-1}kk')$. Forgetting the frame therefore divides by conjugation, and the frame changes fixing $k$ form its centralizer, the automorphisms of the loop. The homotopy fiber of the evaluation $[K/K]\to BK$ over the trivial torsor supplies exactly a frame, and is $K\simeq\Omega BK$.

\textit{The torus.}
Give $T^2=S^1\times S^1$ its square cell structure, with one vertex, two edges and one face. The two edges are based loops with holonomies $k_1,k_2\in K$, and the boundary of the face runs along the word $k_1k_2k_1^{-1}k_2^{-1}$. Filling the face identifies this boundary holonomy with the identity, so for a discrete group a framed local system on $T^2$ is a pair of commuting elements. For an algebraic group one keeps the derived fiber of the group commutator,
\begin{equation}\label{eq:torusBK}
 \Map(T^2,BK)\simeq\big(K^2\times^{\mathrm R}_{K}\{1\}\big)/K ,
\end{equation}
where $K^2\to K$ is $(k_1,k_2)\mapsto k_1k_2k_1^{-1}k_2^{-1}$ and the quotient by conjugation forgets the frame. The derived structure is visible even when every pair commutes. For $K=\bG$ the commutator equation is identically satisfied, and its Koszul algebra is $\OO(\bG^2)\otimes\wedge(\zeta)$ with $\zeta$ in degree $-1$ and $d\zeta=0$. An identically satisfied relation still leaves a class in degree $-1$. This is the source of the odd Cartan generators in Section~\ref{sec:fiber}.

By adjunction $\Map(T^2,\mathcal Y)\simeq L(L\mathcal Y)$ is the double free loop space. It differs from the double based loop space $\Omega^2\mathcal Y=\Map_*(S^2,\mathcal Y)$, which has a different source; the two independent holonomies come from the torus. There is also a differential-geometric picture. On a trivial vector bundle over the real torus with angle coordinates $\theta_1,\theta_2$, the connection $d+X\,d\theta_1+Y\,d\theta_2$ with constant matrices $X$, $Y$ has curvature $[X,Y]\,d\theta_1\wedge d\theta_2$. In this family, flatness is exactly the additive commuting equation $[X,Y]=0$. The paragraph on the double loop space below makes the comparison between the group commutator and the Lie bracket precise.

\textit{Derived loops of a variety.}
For a smooth complex variety $\mathcal Y$ the derived-algebraic version of the free loop space is
\[
 L\mathcal Y=\mathcal Y\times^{\mathrm R}_{\mathcal Y\times\mathcal Y}\mathcal Y ,
\]
both maps being the diagonal. Here $S^1$ is the circle as a homotopy type; the formula does not describe continuous loops in the complex manifold $\mathcal Y(\C)$. On an affine chart $\Spec R$ the functions on $L\mathcal Y$ are $R\otL_{R\otimes R}R$. For the affine line, $R=\C[s]$, the diagonal of the plane has the free resolution
\[
 \C[s_1,s_2]\otimes\wedge(\zeta),\qquad |\zeta|=-1,\quad d\zeta=s_1-s_2 .
\]
Tensoring with the other copy of the diagonal sets $s_1=s_2=s$, the differential becomes zero, and $\OO(L\mathbb A^1)=\C[s]\oplus\C[s]\zeta$. Under a change of coordinate $f(s)$ the generator attached to $f(s_1)-f(s_2)$ restricts to $f'(s)\zeta$, by the difference quotient, so $\zeta$ transforms as $ds$. In dimension $d$ there are $d$ such odd generators, and the Hochschild--Kostant--Rosenberg theorem identifies the result globally:
\begin{equation}\label{eq:loopHKR}
 L\mathcal Y\simeq T_{\mathcal Y}[-1]=\Spec_{\mathcal Y}\Sym_{\OO_{\mathcal Y}}(\Omega_{\mathcal Y}[1]),\qquad
 \OO_{L\mathcal Y}\cong\bigoplus_{j}\Omega^j_{\mathcal Y}[j]
\end{equation}
as sheaves of dg algebras over $\mathcal Y$, with zero internal differential \cite[Props.~1.1--1.2]{BN}. Loop rotation gives rise to the de Rham operator in the mixed-complex description, which we do not use. For $\mathcal Y=\cB$, this is the odd tangent bundle $\Lo$ used below.

\textit{The cotangent bundle and Koszul duality.}
The same exterior algebra appears on the cotangent side, which is why $\Ntilde=T^*\cB$ and $L\cB$ can be compared. Functions on $T^*\mathcal Y$ over $\mathcal Y$ are $\Sym T_{\mathcal Y}$, with even fiber coordinates. For $\mathcal Y=\mathbb A^1$ this is $\C[s,s^*]$, with $s^*$ in degree $0$ and weight $2$. Resolving the zero section $s^*=0$ gives a self-Ext generator in degree $+1$ and weight $-2$. Regrading a class of degree $n$ and weight $\mu$ to degree $n+\mu$ places it in degree $-1$, where it matches $\zeta$. For general $\mathcal Y$ the self-Ext sheaves of the zero section are $\wedge^j\Omega_{\mathcal Y}$, in degree $j$ and weight $-2j$, and after regrading they become \eqref{eq:loopHKR}. Equation~\eqref{eq:shear} below is the precise form of this observation for $\mathcal Y=\cB$.

\paragraph{Restriction to the zero section and Koszul duality.}Let $i:\cB\hookrightarrow \Ntilde$ be the zero section and let $\Perf_{\cB}(\Ntilde)$ be the full category of perfect complexes on $\Ntilde$ supported there. Both categories carry the weight grading of Section~\ref{sec:main}, given by the $\bG$-action generated by the Euler vector field of the cotangent fibers; it preserves the zero section. Then
\begin{equation}\label{eq:completion}
 \HH^n(\Perf \Ntilde)_\mu\xrightarrow{\ \sim\ }\HH^n(\Perf_{\cB}(\Ntilde))_\mu.
\end{equation}
Here is a kernel proof. In the presentable category, the inclusion of supported objects has continuous right adjoint $M\mapsto M\otimes \mathrm R\Gamma_{\cB}\OO_{\Ntilde}$. The associated idempotent on both variables of the kernel description of continuous functors cuts out kernels supported on $\cB\times \cB$ \cite[Thm.~1.2]{BFN}. Indeed the inclusion and its right adjoint give a retraction, and tensoring with the local cohomology object is self-transpose for the pairing $(M,M')\mapsto\RG(\Ntilde,M\otimes M')$. Write $\delta_{\Ntilde}:\Ntilde\to \Ntilde\times \Ntilde$ for the diagonal. The identity on this summand is represented by $\mathscr K=\delta_{\Ntilde*}\mathrm R\Gamma_{\cB}\OO_{\Ntilde}$. By support adjunction its endomorphisms can be computed as $\RHom(\mathscr K,\delta_{\Ntilde*}\OO_{\Ntilde})$. This gives
\[
 \RHom_{\Ntilde}(\mathrm R\Gamma_{\cB}\OO_{\Ntilde},V),\qquad
 V=\delta_{\Ntilde}^!\delta_{\Ntilde*}\OO_{\Ntilde}\cong\bigoplus_j\wedge^jT_{\Ntilde}[-j],
\]
where the last step uses additive HKR on the smooth $\Ntilde$. The ambient category $\Perf \Ntilde$ gives $\RHom_{\Ntilde}(\OO_{\Ntilde},V)$.

For comparison, on a trivializing affine chart $U$ of $\cB$ let $\OO(\Ntilde_U)$ be the polynomial coordinate ring of $\Ntilde_U=\pi^{-1}U$ and let $w_I$ be a nonempty product of distinct fiber coordinates. For fixed $\mu$, maps of weight $\mu$ from $\OO(\Ntilde_U)[w_I^{-1}]$ into $V$ are the derived inverse limit of $V_{\mu-2r|I|}$ for $r\ge0$. These pieces vanish for large $r$ because $\pi_*V$ is bounded below in weight, by $-2N$. The finite \v Cech complex for the punctured fibers gives the same vanishing for the complement of $\cB$. The localization triangle proves \eqref{eq:completion} by descent. This also explains why the individual weight is fixed before taking the comparison.

Let $\Lo=\Spec_{\cB}\Lambda$ with $\Lambda=\bigoplus_{k=0}^N\Omega_{\cB}^k[k]$, its $k$-th summand of weight $-2k$. By \eqref{eq:loopHKR} this is the odd tangent bundle $T_{\cB}[-1]\simeq L\cB$. Regrade a homogeneous cochain of degree $n$ and weight $\mu$ by assigning it degree $n+\mu$, as in the discussion of the cotangent bundle above. All weights occurring in the endomorphism algebras below are even, so this regrading does not change parities and introduces no signs. Koszul duality gives
\begin{equation}\label{eq:shear}
 \HH^n(\Perf_{\cB}(\Ntilde))_\mu\cong\HH^{n+\mu}(\Perf \Lo)_\mu .
\end{equation}
For detail, choose a $G$-linearized vector bundle $P$ generating $\Perf \cB$. In type A a finite sum of homogeneous line bundles suffices by the projective bundle formula along the tower of partial flags. With $\varpi:\Lo\to\cB$ the projection, the complexes $i_*P$ and $\varpi^*P$ generate the supported category and $\Perf\Lo$ respectively, allowing all character twists. For the first assertion filter a coherent sheaf supported on $\cB$ by powers of its ideal. For the second use affineness of $\varpi:\Lo\to \cB$ and conservativity of $\varpi_*$.

The Koszul resolution of the zero section in $\Ntilde$ gives the sheaf of self-Ext algebras of $i_*P$ on $\cB$ as $\End(P)\otimes\wedge^\bullet\Omega_{\cB}$, with $\Omega_{\cB}^k$ in degree $k$ and weight $-2k$. This algebra is formal, multiplicatively. Its cohomology is pure: in weight $-2k$ it sits in the single degree $k$. In each weight, truncate the endomorphism dg algebra at that degree, keeping the cycles there and zero above. Since the cutoff degree is additive in the weight, the truncation is a subalgebra, and it maps by quasi-isomorphisms to the original algebra and to its cohomology. After regrading, the cohomology is the sheaf $\End(P)\otimes\Lambda$ of endomorphisms of $\varpi^*P$. Taking derived global sections of the zigzag and passing to modules gives the equivalence of generated categories. Equivalently, one can verify the regrading on bar cochains, where the difference between output and input weights is $\mu$. This proves \eqref{eq:shear}. The sheaf maps and the linearization of $P$ intertwine pullback by $G$; functorial derived global sections preserve this compatibility. In particular, the identifications on the rational weight pieces are $G$-equivariant.

\paragraph{The trace pairing.}The relative affine algebra $\Lambda$ is finite locally free as a graded $\OO_{\cB}$-module, so the dualizing complex of $\Lo$ over $\C$ is $\RHom_{\cB}(\Lambda,\omega_{\cB}[N])$ on the base, with its natural $\Lambda$-action. Multiplication followed by projection onto $\Omega_{\cB}^N[N]$ gives a perfect pairing with cohomological degree zero. Its trace functional has actual weight $+2N$. With the declared twist convention, this means
\[
 \RHom_{\cB}(\Lambda,\omega_{\cB}[N])\cong\Lambda\langle-2N\rangle .
\]
The target $\omega_{\cB}[N]$ of the trace has internal weight zero. Equivalently, the weights of the dualizing complex are $0,2,\ldots,2N$. The derived scheme $\Lo$ is proper, but $\Perf\Lo$ is not smooth: its Hochschild homology is infinite-dimensional, though finite in each weight. We use no smoothness. Grothendieck--Serre duality on the proper $\Lo$ gives, functorially in perfect $M$ and $M'$, an isomorphism $\RHom(M,M')^\vee\cong\RHom(M',M\otimes\omega_{\Lo})=\RHom(M',M)\langle-2N\rangle$. Thus for $\mathscr D=\Perf\Lo$ the dual diagonal bimodule is $\mathscr D^\vee\cong\mathscr D\langle-2N\rangle$. For any category $\mathscr D$ the identity
\[
 \RHom_{\mathscr D^e}(\mathscr D,\mathscr D^\vee)
     \cong(\mathscr D\otL_{\mathscr D^e}\mathscr D)^\vee
\]
is the tensor--Hom adjunction. Taking duals one weight at a time, at degree zero it now gives
\begin{equation}\label{eq:pair}
 \HH^0(\Perf \Lo)_\mu
       \cong\big(\HH_0(\Perf \Lo)_{-2N-\mu}\big)^\vee .
\end{equation}
In particular, the center edge $\mu=-2a$ is paired with $-2(N-a)$. This calculation uses properness and the explicit dualizing bimodule.

\paragraph{The double loop space of the flag variety.}For a perfect derived scheme $\mathcal Z$ with diagonal $\delta_{\mathcal Z}:\mathcal{Z}\to \mathcal{Z}\times \mathcal{Z}$, evaluation of the identity kernel along the diagonal and derived base change give its trace \cite{BFN},
\[
 \RG(\mathcal Z,\mathrm L\delta_{\mathcal Z}^*\delta_{\mathcal Z*}\OO_{\mathcal Z})\cong\RG(L\mathcal Z,\OO_{L\mathcal Z}).
\]
This computes Hochschild chains of $\Perf \mathcal Z$. Applied to $\mathcal Z=\Lo\simeq L\cB$ (see \eqref{eq:loopHKR} and \cite[Prop.~1.1]{BN}), which is functorial in $\cB$, it gives $L\Lo\simeq L(L\cB)\simeq\Map(T^2,\cB)$. Hence the ordinary $G$-module underlying the direct sum of the weight pieces of $\HH_0(\Perf \Lo)$ is $\mH^0\RG(\Map(T^2,\cB),\OO)$. These weights lie in $[-2N,0]$. Indeed, by the analogue of \eqref{eq:loopHKR} for the derived scheme $\Lo$ \cite{BN}, $\OO_{L\Lo}\cong\Sym_{\OO_{\Lo}}(\mathbb L_{\Lo}[1])$, and the cotangent complex $\mathbb L_{\Lo}$ is an extension of $\varpi^*\Omega_{\cB}[1]$, of weight $-2$, by $\varpi^*\Omega_{\cB}$, of weight $0$. Hence each weight piece of $\varpi_*\OO_{L\Lo}$ has a finite filtration whose graded pieces are among the
\[
 \Omega^i_{\cB}[i]\otimes\Omega^j_{\cB}[j]\otimes\Sym^k(\Omega_{\cB})[2k],\qquad\text{of weight }-2(i+k).
\]
Such a piece contributes to degree-zero hypercohomology only through $\mH^{i+j+2k}(\cB,-)$, which vanishes unless $i+j+2k\le N$. Therefore $\HH_0(\Perf\Lo)_w=0$ for $w\notin[-2N,0]$, and each $\HH_0(\Perf\Lo)_w$ is finite-dimensional. By \eqref{eq:pair}, also $\HH^0(\Perf\Lo)_\mu=0$ for $\mu\notin[-2N,0]$. In particular the summands $0\le n\le 2N$ of \eqref{eq:chain} account for all of $\HH_0(\Perf\Lo)$.

We identify this mapping space with $\cF_0$. A reduction of the trivial $G$-torsor to $B$ is a flag, so $\cB\simeq BB\times_{BG}\mathrm{pt}$ as stacks. Mapping out of $T^2$ preserves this fiber product, which gives the cartesian square
\[
 \begin{array}{ccc}
  \Map(T^2,\cB)&\longrightarrow&\Map(T^2,BB)\\[2pt]
  \big\downarrow&&\big\downarrow\\[2pt]
  \mathrm{pt}&\longrightarrow&\Map(T^2,BG),
 \end{array}
\]
whose bottom arrow selects the trivial $G$-local system. A point of $\Map(T^2,\cB)$ is thus a $B$-local system on $T^2$ together with a trivialization of the induced $G$-local system. On ordinary points, its two holonomies are the identity and the remaining datum is a flag; the derived structure records how the equations meet there. By \eqref{eq:torusBK} for $K=B,G$, pullback to the trivial pair in $G$ gives the $G\times^B(-)$-bundle induced from the derived fiber between the two commutator loci at $(1,1)$:
\[
 \Map(T^2,\cB)\simeq\Big(G\times^B\big(B^2\times^{\mathrm R}_B\{1\}\big)\Big)\times^{\mathrm R}_{G^2\times^{\mathrm R}_G\{1\}}\{(1,1)\}.
\]
It remains to pass from the group commutators to the Lie brackets, which replaces the right-hand side by $\cF_0=(G\times^B\Com_{\fb}^{\rm der})\times^{\mathrm R}_{\Com_{\g}^{\rm der}}\{0\}$.

Since the fiber is taken at the trivial pair, one may first replace both ambient diagrams by their completions there, without any boundedness assumption on the final derived fiber. In a local Koszul model write $R_1=\OO_{G^2,(1,1)}$, $\mathrm K_G$ for the derived commutator algebra for $G$ over $R_1$, $\mathrm K_B$ for the one for $B$, and $\C$ for the residue field. Localization at $(1,1)$ does not change $\mathrm K_B\otL_{\mathrm K_G}\C$, since $B^2\to G^2$ meets the fiber only at $(1,1)$. The ring of $B^2$ is a quotient of the ambient ring. Flatness of the noetherian completion and the finite Koszul models give
\[
 \widehat{\mathrm K}_G=\mathrm K_G\otimes_{R_1}\widehat R_1,\qquad
 \widehat{\mathrm K}_B\cong \mathrm K_B\otL_{\mathrm K_G}\widehat{\mathrm K}_G,\qquad
 \widehat{\mathrm K}_B\otL_{\widehat{\mathrm K}_G}\C\cong \mathrm K_B\otL_{\mathrm K_G}\C .
\]
The same argument applies to the Lie algebra pair.

To compare the two completed diagrams, use the formal exponential $(k_1,k_2)=(e^X,e^Y)$. The first-order term of the group commutator is the Lie bracket, and in fact $\log(e^Xe^Ye^{-X}e^{-Y})$ is the product of $[X,Y]$ with an invertible matrix of formal power series in $(X,Y)$, which is $G$-equivariant and preserves $\fb$ on upper triangular inputs. This invertible change of equations identifies the two Koszul complexes, compatibly for $B\subset G$. We obtain $\Map(T^2,\cB)\simeq \cF_0$ as $G$-spaces. Only the underlying $G$-module is required from this comparison.

The double loop model produces the bracket of $\fb$, the Lie algebra of the structure group $B$, while Ginzburg's Theorem~\ref{thm:ginzburg} uses the bracket with target $\fn$, the space that actually contains the commutator. The difference is the abelian quotient $\fb/\fn=\h$: as in the example $K=\bG$ after \eqref{eq:torusBK}, its commutator equations hold identically and contribute odd Cartan generators with zero differential. They need not split off $G$-equivariantly, and the proof of Corollary~\ref{cor:fiber} handles them by filtering by the ideal they generate.

\begin{proof}[Proof of Theorem~\ref{thm:dual}]
In \eqref{eq:hkr} the Hochschild degree on $\Ntilde$ is $n=i+j$ and $\mu=-n$. Equations \eqref{eq:completion} and \eqref{eq:shear} take precisely these summands to $\HH^0(\Perf \Lo)$, as displayed in \eqref{eq:chain}. Equation \eqref{eq:pair}, the weight bound and the double loop calculation above, and Corollary~\ref{cor:fiber} give $\zl_0\cong\DF_m^\vee$. Each step is compatible with $G$. This is a vector-space duality with $G$-action. The products in Theorem~\ref{thm:main} come from the Taylor map, not from this duality (Remark~\ref{rem:star}).
\end{proof}

\section{Proof of the main theorem and a normality criterion}\label{sec:normal}
\begin{proof}[Proof of Theorem~\ref{thm:main}]
Proposition~\ref{prop:surjection} gives $\dim\zl_0^G\ge\dim \mathsf A_m$. Theorem~\ref{thm:dual}, reductivity, and Corollary~\ref{cor:fiber} give
$\dim\zl_0^G=\dim\DF_m^G\le\dim\DC_m=\dim \mathsf A_m$. The last equality and the value $(m+1)^{m-1}$ follow from Haiman \cite{Haiman}. Thus $\TT$ is injective, which proves (i) and the dimension formulas in (iii). The bigraded dimension formula follows from Lemma~\ref{lem:eval} and the apolar pairing \eqref{eq:apolar}. As a by-product, the surjection $\DC_m\to\DF_m^G$ of Corollary~\ref{cor:fiber} is a bigraded ring isomorphism, thanks to equality of total dimensions and homogeneity of the Cartan coordinate map. This requires no bigrading on the module duality.

For (ii), the map $z\mapsto\TT(z)\Delta$ is the isomorphism of (i) followed by evaluation at $\Delta$. Evaluation is an algebra isomorphism $\mathsf A_m\to(\DHarm_m,\star)$ by construction of $\star$ in Section~\ref{sec:main}, and it reflects the first degree by Lemma~\ref{lem:eval}. The images of $t_i$, $\xi_r$ and $\tau=\xi_1$ are read off from (i).

For the socle in (iii), an operator $\psi$ of bidegree $(a,b)$ gives a polynomial $\psi\Delta$ of $\ux$-degree $N-a$. All $\partial_{x_i}$ annihilate it precisely when it is independent of $\ux$. Then all $E_r$ annihilate it too. The $\ux$-degree-zero diagonal harmonics are the ordinary harmonics in the $\uy$ variables, of dimension $m!$. This proves the socle statement directly in $\mathsf A_m$. Finally the restriction of $T_{\Ntilde}$ to the zero section is $\Omega_{\cB}\oplus T_{\cB}$. Restriction commutes with contraction by each pulled-back $c_i$, and on the $b=0$ edge it is the identity of $\mathsf C_m$. If a bihomogeneous class $z$ of second degree $b$ restricts to zero, so does $D_{\uy}^bz$, hence $\TT(z)=0$ and $z\in\ker\TT=0$.
\end{proof}

\begin{cor}\label{cor:weyl}
The invariant center carries an $\W_m$-action extending its usual action on $\mathsf C_m$ and commuting with the Lefschetz $\mathfrak{sl}_2$. As a module for these actions it is identified with the diagonal harmonics twisted by sign, with degrees $(N-a,b)$ on the harmonic side.
\end{cor}
\begin{proof}
Permute simultaneously the $x_i,y_i$ in the operator algebra. This permutes $\partial_{x_i}$ and fixes every $E_r$. Its action descends to $\mathsf A_m$ because $w\Delta=\mathrm{sgn}(w)\Delta$. Evaluation at $\Delta$ therefore intertwines the transported action with the sign-twisted action on the harmonics. On this space $\mathrm f=\sum y_i\partial_{x_i}$ corresponds to multiplication by $\tau$, and $\mathrm h=\deg_{\ux}-\deg_{\uy}=N-a-b=N-j$ agrees with the geometric Lefschetz grading \cite[Thm.~4.3]{LQone}. Choose the convention $[\mathrm e,\mathrm f]=\mathrm h$ for the Lefschetz triple $(\mathrm e,\mathrm f,\mathrm h)$. In a finite-dimensional $\mathfrak{sl}_2$-module, $\mathrm f$ and $\mathrm h$ determine $\mathrm e$. Indeed if $\mathrm e$ and $\mathrm e'$ both complete $(\mathrm f,\mathrm h)$ to an $\mathfrak{sl}_2$-triple, then $\mathrm e-\mathrm e'$ has weight $2$ in the endomorphism representation and is killed by $\mathrm{ad}(\mathrm f)$, whereas a lowest weight vector has nonpositive weight. Consequently the usual raising operator $\sum x_i\partial_{y_i}$ corresponds to the geometric raising operator, and both commute with $\W_m$.
\end{proof}
Thus, whenever $\zl_0=\zl_0^G$, the construction also supplies the abstract action in \cite[Conj.~4.9]{LQone}. 

\begin{cor}\label{cor:normal}
The reduced isospectral commuting variety $\Xiso$ is normal if and only if $\zl_0=\zl_0^G$. Equivalently, it is normal if and only if $\dim\zl_0=(m+1)^{m-1}$. In particular it is normal for $\s_m$ and $\mathfrak{gl}_m$ when $2\le m\le8$.
\end{cor}
\begin{proof}
Let $R=\C[\g^2]$. The rings $\C[\Xiso]\subseteq\C[\Xn]$ are both finite graded $R$-modules. Indeed, $\h^2\to\h^2/\W_m$ is finite, reduction preserves finiteness, and normalization in finite type over $\C$ is finite. The ring $\C[\Xiso]$ is generated by $R$ and the coordinates of $\h^2$, on which $G$ acts trivially. Indeed, conjugation by $g\in G$ carries a common invariant flag $F_\bullet$ of $(X,Y)$ to the flag $gF_\bullet$ of $(gXg^{-1},gYg^{-1})$ and intertwines the actions on corresponding quotient lines, so the scalars $x_i,y_i$ do not change; only $\W_m$ permutes them. If $\C[\Xn]=\C[\Xiso]$, the images of the $\h^2$-coordinates therefore generate $\C[\Xn]/R_+\C[\Xn]=\DF_m$, so $G$ acts trivially on $\DF_m$. Conversely, if $G$ acts trivially, then $\DF_m=\DF_m^G$, which is generated by the images of the Cartan coordinates by Corollary~\ref{cor:fiber}. By the proof of that corollary, these are the images of the $\h^2$-coordinates of $\C[\Xiso]$. Consequently $\C[\Xn]=\C[\Xiso]+R_+\C[\Xn]$, and graded Nakayama applied to $\C[\Xn]/\C[\Xiso]$ gives $\C[\Xn]=\C[\Xiso]$. Theorem~\ref{thm:dual} identifies the two triviality tests, and Theorem~\ref{thm:main} supplies the dimension. Triviality for $m=2,3,4$ is recorded in \cite[\S3, following Rem.~3.12]{LQderived}, and $m=5$ is \cite[Thm.~4.5]{HV}; these data are collected in \cite{Atlas}, which also contains certificates of triviality for $6\le m\le8$. For $\mathfrak{gl}_m$, the two scalar coordinates split off as an affine-plane factor.
\end{proof}
\begin{rem}\label{rem:hilb}
The diagonal coinvariants enter this paper through the commuting variety, but they have a second geometric source. Let $\mathcal H_m=\mathrm{Hilb}^m(\C^2)$ with Hilbert--Chow morphism $\rho:\mathcal H_m\to\Sym^m(\C^2)$, and let $\Xiso^{\rm Hilb}_m=\big(\mathcal H_m\times_{\Sym^m(\C^2)}(\C^2)^m\big)_{\re}$ be Haiman's isospectral Hilbert scheme. Its projection to $\mathcal H_m$ is finite and flat of degree $m!$, and the pushforward of its structure sheaf is the Procesi bundle $\mathcal P$. On the punctual locus $\mathcal H_m^0=\rho^{-1}(m\cdot0)$, which is reduced, Haiman's vanishing theorem \cite[Thm.~2.2]{Haiman} gives
\[
 \DC_m\cong\mH^0(\mathcal H_m^0,\mathcal P|_{\mathcal H_m^0}),\qquad \mH^j(\mathcal H_m^0,\mathcal P|_{\mathcal H_m^0})=0\quad(j>0),
\]
see also \cite{Survey}. Here the variables are the coordinates of $m$ ordered points of the plane; passing to trace-zero coordinates does not change the ring, since $\sum_ix_i$ and $\sum_iy_i$ lie in the ideal. In both constructions one orders the points of a joint spectrum and then looks over the most degenerate point: the fiber of $\Xn$ over the zero matrix pair here, the punctual Hilbert scheme there. The rank $m!$ of $\mathcal P$ counts a generic fiber, while $(m+1)^{m-1}$ counts sections over $\mathcal H_m^0$. 
\end{rem}

\section{Examples}\label{sec:examples}

For $m=3,4$, the principal-block center is $G$-invariant, so
Theorem~\ref{thm:main} identifies $\zl_0=\zl_0^G$ with $\mathsf A_m$.
We use the center generators $t_1,\ldots,t_m$ and
$\xi_1,\ldots,\xi_{m-1}$, with $\xi_1=\tau$.
Under this identification, $t_i$ is the class of $\partial_{x_i}$
and $\xi_r$ is the class of $\sum_j y_j\partial_{x_j}^{\,r}$.
The grading and the generator degrees are
\[
 (a,b)=\left(\frac{i+j}{2},\frac{j-i}{2}\right),
 \qquad
 \deg t_i=(1,0),\quad \deg\tau=(1,1),\quad
 \deg\xi_r=(r,1).
\]
The tables below give $\dim \zl_0^{a,b}$; omitted entries are zero. These bigraded dimensions, and those for $m=2,5$, are recorded in the database \cite{Atlas}.

\paragraph{The case \texorpdfstring{$\mathfrak{sl}_3$}{sl(3)}.}
The bigraded dimensions are
\[
\begin{array}{c|rrrr}
 a\backslash b & 0 & 1 & 2 & 3 \\
 \hline
 0 & 1 &   &   &   \\
 1 & 2 & 1 &   &   \\
 2 & 2 & 3 & 1 &   \\
 3 & 1 & 2 & 2 & 1
\end{array}
\qquad
\dim \zl_0(\mathfrak{sl}_3)=16.
\]
There is an isomorphism of bigraded algebras
\[
 \zl_0(\mathfrak{sl}_3)
 \cong \mathbb C[t_1,t_2,t_3,\tau,\xi_2]/I_3,
\]
where
\[
 I_3=\left(
 \begin{gathered}
 e_1(\ut),\ e_2(\ut),\ e_3(\ut),\qquad
 \xi_2t_i+\tau t_i^2\quad(1\leq i\leq3),\\
 \tau\xi_2,\quad \xi_2^2,\quad
 t_i\tau^3\quad(1\leq i\leq3),\quad \tau^4
 \end{gathered}
 \right).
\]
The minimal homogeneous relations have multiplicity one in degrees
$(1,0)$, $(2,0)$, $(3,0)$, $(3,2)$, $(4,2)$ and $(4,4)$,
and multiplicity two in degrees $(3,1)$ and $(4,3)$.
These counts include $e_1(\ut)$.
The socle is $\bigoplus_b\zl_0^{3,b}$, of dimension $6$.

\paragraph{The case \texorpdfstring{$\mathfrak{sl}_4$}{sl(4)}.}
The bigraded dimensions are
\[
\begin{array}{c|rrrrrrr}
 a\backslash b & 0 & 1 & 2 & 3 & 4 & 5 & 6 \\
 \hline
 0 & 1 &   &    &   &   &   &   \\
 1 & 3 & 1 &    &   &   &   &   \\
 2 & 5 & 4 & 1  &   &   &   &   \\
 3 & 6 & 9 & 4  & 1 &   &   &   \\
 4 & 5 & 11& 9  & 4 & 1 &   &   \\
 5 & 3 & 8 & 11 & 9 & 4 & 1 &   \\
 6 & 1 & 3 & 5  & 6 & 5 & 3 & 1
\end{array}
\qquad
\dim \zl_0(\mathfrak{sl}_4)=125.
\]
There is an isomorphism of bigraded algebras
\[
 \zl_0(\mathfrak{sl}_4)
 \cong \mathbb C[t_1,t_2,t_3,t_4,\tau,\xi_2,\xi_3]/I_4,
\]
where $I_4$ is generated by the families in the following table.
Unless stated otherwise, $1\leq i,j\leq4$.
The last column counts minimal homogeneous relations in each degree;
the displayed families can contain dependent generators.
\[
\begin{array}{c|l|r}
 (a,b) & \text{generators of }I_4 & \text{number} \\
 \hline
 (k,0),\ 1\leq k\leq4
   & e_k(\ut) & 4 \\[2pt]
 (4,1) & t_i\xi_3+t_i^2\xi_2+t_i^3\tau & 3 \\[2pt]
 (4,2) & \xi_2^2+2\tau\xi_3 & 1 \\[2pt]
 (5,2) & \xi_2\xi_3 & 1 \\[2pt]
 (6,2) & \xi_3^2 & 1 \\[2pt]
 (6,3) & \begin{aligned}[t]
   &t_i\tau\xi_2(\xi_2+t_i\tau),\\
   &(t_i+t_j)\tau\xi_2^2-2t_it_j\tau^2\xi_2
     \quad(i<j)
   \end{aligned} & 5 \\[3pt]
 (6,4) & \tau^2\xi_2^2,\quad t_i\tau^3(4\xi_2+t_i\tau) & 4 \\[2pt]
 (6,5) & \tau^4\xi_2 & 1 \\[2pt]
 (7,5) & t_it_j\tau^5 & 2 \\[2pt]
 (7,6) & t_i\tau^6 & 3 \\[2pt]
 (7,7) & \tau^7 & 1
\end{array}
\]
The socle is $\bigoplus_b\zl_0^{6,b}$, of dimension $24$.

These presentations have a uniform source. For $i\ne j$ and $k\geq m$,
let $Q_{ij}=\sum_{r+s=k,\,r,s>0}
\partial_{x_i}^{\,r}\partial_{x_j}^{\,s}$.
Then $(\partial_{x_i}-\partial_{x_j})Q_{ij}\Delta
=(\partial_{x_i}^{\,k}\partial_{x_j}
-\partial_{x_i}\partial_{x_j}^{\,k})\Delta=0$.
The polynomial $Q_{ij}\Delta$ is therefore symmetric in $x_i,x_j$
(it depends on them only through their sum) and alternating under their
interchange, hence zero. With $\partial_{x_i}^{\,m}\Delta=0$, and since
$\partial_{x_j}^{\,r}\Delta=0$ for $r\geq m$, this proves in $\mathsf A_m$ the relations
\[
 \sum_{r=1}^{m-1}E_r\partial_{x_i}^{\,m-r}=0,
 \qquad
 [z^k]\left(\sum_{r=1}^{m-1}E_r z^r\right)^2=0
 \quad(k\geq m).
\]
Under $E_r\mapsto\xi_r$ and $\partial_{x_i}\mapsto t_i$ they become the relations in the tables. For example, the second relation at $m=4$ and $k=4$ is
$\xi_2^2+2\tau\xi_3=0$.

One verification is to apply every relation to $\Delta$ and count standard
monomials of the presented quotients over $\mathbb Q$ after eliminating $t_m$
with $e_1$. Graded reverse lexicographic order in
$t_1,\ldots,t_{m-1},\xi_1,\ldots,\xi_{m-1}$ gives $16$ and $125$ standard
monomials respectively. Grouped by $a$, their counts are $(1,3,6,6)$ and
$(1,4,10,20,30,36,24)$. Since these totals are Haiman's dimensions, the
surjections of the presented quotients onto the operator algebras are
isomorphisms. Let $I$ be the ideal of relations in the polynomial ring on all
$t_i$ and $\xi_r$, before eliminating $t_m$, and let $\mathfrak m$ be its
homogeneous maximal ideal. Then $\dim I/\mathfrak m I$ is $10$ and $26$, so
these are the numbers of minimal homogeneous relations, including
$e_1,\ldots,e_m$. Together with the known full-center dimensions,
Proposition~\ref{prop:surjection} already identifies these rings with the whole principal-block
centers in these ranks.

\paragraph{The cases \texorpdfstring{$6\le m\le8$}{m=6,7,8}.}
For these ranks the equality $\zl_0=\zl_0^G$ is computer-assisted. The certificates in \cite{Atlas} reduce the absence of nontrivial $G$-modules in $\zl_0$, by an induction on the size of the flag variety and an exhaustive Borel--Weil--Bott support analysis, to finitely many Bernstein--Gelfand--Gelfand multiplicity complexes on flag varieties of smaller rank, and settle these by exact rank computations with integer matrices and certified nonzero minors. The reduction and its hypotheses are documented in \cite{Atlas}. No bigraded tables of $\zl_0$ are computed for these ranks; the dimensions $(m+1)^{m-1}$ come from Theorem~\ref{thm:main}.

\paragraph{Examples where \texorpdfstring{$G$}{G}-invariance fails.}
We have already mentioned that an explicit computation by hand in type $B_2$ \cite[Appendix~A.2]{LQtwo} shows that $\zl_0$ contains a nontrivial $G$-module, where $G$ now denotes the simply connected group with Lie algebra $\g$. Nontrivial $\g$-modules also appear in the decomposition of $\zl_0$ in types $G_2, B_3, C_3$, thanks to the computations in \cite[\S4]{HV}; the resulting decompositions are tabulated in \cite{Atlas}. 

The proof of the first assertion of Corollary~\ref{cor:normal} uses only Theorems~\ref{thm:ginzburg} and~\ref{thm:dual} and the invariant part of Corollary~\ref{cor:fiber}, which hold for any simple $\g$, with $\ell$ as in \cite{BL}. In general types, the joint spectrum map is the one of \cite{Gin}, the surjection $\C[\h^2]\to\C[\Xn]^G$ is \cite[Thm.~1.6.1(ii)]{Gin}, and $\Perf\cB$ is generated by the homogeneous line bundles $\OO(k\rho)$, $0\le k\le N$. Hence in every type $\zl_0=\zl_0^G$ if and only if the reduced isospectral commuting variety $\Xiso$ is normal. In line with this criterion, in \cite{Gin}, immediately after Corollary 1.7.4, we find the statement that $\Xiso$ is not normal at the exceptional principal nilpotent pair in type $E_7$. 
Moreover, there is computational evidence that $\zl_0 \neq \zl_0^G$ also in type $D_4$.  This suggests that $\zl_0=\zl_0^G$ is a feature of type $A$.

\bibliographystyle{amsplain}
{\small\bibliography{type_a_invariant_center}}

\vspace{0.25in}

\noindent N.~H.: { \sl \small Department of Mathematics, \'{E}cole Polytechnique F\'{e}d\'{e}rale de Lausanne,  SB MATH TAN, MA C3 535 (B\^atiment MA), Station 8, CH-1015 Lausanne, Switzerland} \newline \noindent {\tt \small email: nicolas.hemelsoet@gmail.com}

\vspace{0.1in}

\noindent A.~L.: { \sl \small Department of Mathematics, \'{E}cole Polytechnique F\'{e}d\'{e}rale de Lausanne,  SB MATH TAN, MA B3 445 (B\^atiment MA), Station 8, CH-1015 Lausanne, Switzerland} \newline \noindent {\tt \small email: anna.lachowska@epfl.ch}

\vspace{0.1in}

\noindent Y.~Q.: { \sl \small Department of Mathematics, University of Virginia, Charlottesville, VA 22904, USA} \newline \noindent {\tt \small email: you.qi@virginia.edu}

\end{document}